\documentclass[11pt]{amsart}

\usepackage{import}
\usepackage[T1]{fontenc}

\usepackage{mathabx}
\usepackage{bbm}
\usepackage[T1]{fontenc}
\usepackage{amsfonts}
\usepackage{braket}
\usepackage{mathrsfs}
\usepackage{stmaryrd}
\usepackage{upgreek}
\usepackage{textcomp}

\usepackage{extarrow}
\usepackage{enumerate}
\usepackage{enumitem}
\usepackage{graphicx}
\usepackage[colorlinks=true, linkcolor=blue]{hyperref}
\usepackage{mathtools}
\usepackage{mathtext}
\usepackage{amsmath}
\usepackage{amssymb}
\usepackage{amsthm}
\usepackage{tikz}
\usetikzlibrary{arrows.meta, positioning}
\usepackage[all,cmtip]{xy}
\usepackage[citestyle=alphabetic, backend=biber,
 bibstyle=alphabetic, giveninits=true, uniquelist = false, uniquename=init, isbn=false, maxcitenames=3, 
 maxbibnames=999, doi=false, url=false
 ]{biblatex}
\usepackage[a4paper,margin=1.2in]{geometry}

\usepackage[colorinlistoftodos, textwidth=\marginparwidth]{todonotes}
\setuptodonotes{fancyline}
\usepackage{setspace} 

\theoremstyle{plain}
\newtheorem{thm}{Theorem}[section]
\newtheorem*{thm*}{Theorem}
\newtheorem{introthm}{Theorem}
\newtheorem{lem}[thm]{Lemma}
\newtheorem{cor}[thm]{Corollary}
\newtheorem{prop}[thm]{Proposition}

\theoremstyle{remark}
\newtheorem{rmk}[thm]{Remark}

\newtheorem*{rmk*}{Remark}

\theoremstyle{definition}
\newtheorem{defn}[thm]{Definition}

\newtheorem*{const*}{Construction}

\theoremstyle{plain}

\newcounter{NC}

\usetikzlibrary{arrows}
\usetikzlibrary{matrix}
\usetikzlibrary{shapes}
\usetikzlibrary{snakes}
\usetikzlibrary{matrix}

\DeclareMathOperator{\Spec}{\textup{Spec}}

\DeclareMathOperator{\et}{\textup{et}}

\DeclareMathOperator{\mm}{{\mathfrak{m}}}

\DeclareMathOperator{\pr}{\textup{pr}}

\DeclareMathOperator{\tr}{\textup{tr}}

\newtheorem*{ack}{Acknowledgement}

\numberwithin{equation}{section}

\def \sep {{\rm sep}}
\def \sp {{\rm sp}}
\def \tr {{\rm tr}}

\newcommand{\Br}{\mathrm{Br}}
\newcommand{\calO}{\mathcal{O}}

\newcommand{\calX}{\mathcal{X}}
\newcommand{\calY}{\mathcal{Y}}

\newcommand{\calH}{\mathcal{H}}

\newcommand{\Nis}{{\rm Nis}}
\newcommand{\ur}{\mathrm{ur}}
\newcommand{\Cor}{\mathbf{Cor}}
\newcommand{\CI}{\mathbf{CI}}

\newcommand{\PST}{\mathbf{PST}}
\newcommand{\RSC}{\mathbf{RSC}_\Nis}
\newcommand{\MCor}{\mathbf{\underline{M}Cor}}

\newcommand{\MPST}{\mathbf{\underline{M}PST}}
\newcommand{\MNST}{\mathbf{\underline{M}NST}}
\newcommand{\HI}{\mathbf{HI}}
\newcommand{\NST}{\mathbf{NST}}
\newcommand{\tame}{\mathrm{tame}}
\newcommand{\Sm}{\mathbf{Sm}}

\newcommand{\Cok}{{\rm Coker}}
\newcommand{\fm}{\mathfrak{m}}
\newcommand{\bbP}{\mathbb{P}}

\newcommand{\dlog}{\operatorname{dlog}}

\begin{document}

\title[Tame subgroups]{Tame subgroups of ramified \'etale motivic cohomology with $p$-torsion coefficients in characteristic $p>0$}

\author[S. Otabe]{Shusuke Otabe}
\address
{
Graduate School of Engineering, Nagoya Institute of Technology, Nagoya, Aichi, Japan
}
\email{shusuke.otabe@nitech.ac.jp}

\author[K. R\"ulling]{Kay R\"ulling}
\address{School of Mathematics and Natural Sciences, University of Wuppertal,
Gau{\ss}stra{\ss}e 20, 42119 Wuppertal, Germany}
\email{ruelling@uni-wuppertal.de}

\author[L. Zhang]{Lei Zhang}
\address
{School of Mathematics, Sun Yat-Sen University, Zhuhai, Guangdong Province, China
}
\email{zhanglei85@mail.sysu.edu.cn}

\date{\today}


\global\long\def\A{\mathbb{A}}

\global\long\def\Ab{(\textup{Ab})}

\global\long\def\C{\mathbb{C}}

\global\long\def\Cat{(\textup{Cat})}

\global\long\def\Di#1{\textup{D}(#1)}

\global\long\def\E{\mathbb{E}}

\global\long\def\F{\mathbb{F}}

\global\long\def\GCov{G\textup{-Cov}}

\global\long\def\Gcat{(\textup{Galois cat})}

\global\long\def\Gfsets#1{#1\textup{-fsets}}

\global\long\def\Gm{\mathbb{G}_{m}}

\global\long\def\GrCov#1{\textup{D}(#1)\textup{-Cov}}

\global\long\def\Grp{(\textup{Grps})}

\global\long\def\Gsets#1{(#1\textup{-sets})}

\global\long\def\HCov{H\textup{-Cov}}

\global\long\def\MCov{\textup{D}(M)\textup{-Cov}}

\global\long\def\MHilb{M\textup{-Hilb}}

\global\long\def\N{\mathbb{N}}

\global\long\def\PGor{\textup{PGor}}

\global\long\def\PGrp{(\textup{Profinite Grp})}

\global\long\def\PP{\mathbb{P}}

\global\long\def\Pj{\mathbb{P}}

\global\long\def\Q{\mathbb{Q}}

\global\long\def\RCov#1{#1\textup{-Cov}}

\global\long\def\RR{\mathbb{R}}

\global\long\def\Sch{\textup{Sch}}

\global\long\def\WW{\textup{W}}

\global\long\def\Z{\mathbb{Z}}

\global\long\def\acts{\curvearrowright}

\global\long\def\alA{\mathscr{A}}

\global\long\def\alB{\mathscr{B}}

\global\long\def\arr{\longrightarrow}

\global\long\def\arrdi#1{\xlongrightarrow{#1}}

\global\long\def\catC{\mathscr{C}}

\global\long\def\catD{\mathscr{D}}

\global\long\def\catF{\mathscr{F}}

\global\long\def\catG{\mathscr{G}}

\global\long\def\comma{,\ }

\global\long\def\covU{\mathcal{U}}

\global\long\def\covV{\mathcal{V}}

\global\long\def\covW{\mathcal{W}}

\global\long\def\duale#1{{#1}^{\vee}}

\global\long\def\fasc#1{\widetilde{#1}}

\global\long\def\fsets{(\textup{f-sets})}

\global\long\def\iL{r\mathscr{L}}

\global\long\def\id{\textup{id}}

\global\long\def\la{\langle}

\global\long\def\odi#1{\mathcal{O}_{#1}}

\global\long\def\ra{\rangle}

\global\long\def\set{(\textup{Sets})}

\global\long\def\sets{(\textup{Sets})}

\global\long\def\shA{\mathcal{A}}

\global\long\def\shB{\mathcal{B}}

\global\long\def\shC{\mathcal{C}}

\global\long\def\shD{\mathcal{D}}

\global\long\def\shE{\mathcal{E}}

\global\long\def\shF{\mathcal{F}}

\global\long\def\shG{\mathcal{G}}

\global\long\def\shH{\mathcal{H}}

\global\long\def\shI{\mathcal{I}}

\global\long\def\shJ{\mathcal{J}}

\global\long\def\shK{\mathcal{K}}

\global\long\def\shL{\mathcal{L}}

\global\long\def\shM{\mathcal{M}}

\global\long\def\shN{\mathcal{N}}

\global\long\def\shO{\mathcal{O}}

\global\long\def\shP{\mathcal{P}}

\global\long\def\shQ{\mathcal{Q}}

\global\long\def\shR{\mathcal{R}}

\global\long\def\shS{\mathcal{S}}

\global\long\def\shT{\mathcal{T}}

\global\long\def\shU{\mathcal{U}}

\global\long\def\shV{\mathcal{V}}

\global\long\def\shW{\mathcal{W}}

\global\long\def\shX{\mathcal{X}}

\global\long\def\shY{\mathcal{Y}}

\global\long\def\shZ{\mathcal{Z}}

\global\long\def\st{\ | \ }

\global\long\def\stA{\mathcal{A}}

\global\long\def\stB{\mathcal{B}}

\global\long\def\stC{\mathcal{C}}

\global\long\def\stD{\mathcal{D}}

\global\long\def\stE{\mathcal{E}}

\global\long\def\stF{\mathcal{F}}

\global\long\def\stG{\mathcal{G}}

\global\long\def\stH{\mathcal{H}}

\global\long\def\stI{\mathcal{I}}

\global\long\def\stJ{\mathcal{J}}

\global\long\def\stK{\mathcal{K}}

\global\long\def\stL{\mathcal{L}}

\global\long\def\stM{\mathcal{M}}

\global\long\def\stN{\mathcal{N}}

\global\long\def\stO{\mathcal{O}}

\global\long\def\stP{\mathcal{P}}

\global\long\def\stQ{\mathcal{Q}}

\global\long\def\stR{\mathcal{R}}

\global\long\def\stS{\mathcal{S}}

\global\long\def\stT{\mathcal{T}}

\global\long\def\stU{\mathcal{U}}

\global\long\def\stV{\mathcal{V}}

\global\long\def\stW{\mathcal{W}}

\global\long\def\stX{\mathcal{X}}

\global\long\def\stY{\mathcal{Y}}

\global\long\def\stZ{\mathcal{Z}}

\global\long\def\then{\ \Longrightarrow\ }

\global\long\def\L{\textup{L}}

\global\long\def\l{\textup{l}}

\newcommand{\lp}{{\textup{(}}}
\newcommand{\rp}{{\textup{)}}}
\newcommand{\lb}{{\textup{[}}}
\newcommand{\rb}{{\textup{]}}}

\newcommand{\B}{{\mathbb B}}
\newcommand{\D}{{\mathbb D}}
\newcommand{\G}{{\mathbb G}}
\renewcommand{\H}{{\mathbb H}}
\newcommand{\I}{{\mathbb I}}
\newcommand{\J}{{\mathbb J}}
\newcommand{\M}{{\mathbb M}}
\renewcommand{\P}{{\mathbb P}}
\newcommand{\R}{{\mathbb R}}
\newcommand{\T}{{\mathbb T}}
\newcommand{\U}{{\mathbb U}}
\newcommand{\V}{{\mathbb V}}
\newcommand{\W}{{\mathbb W}}
\newcommand{\X}{{\mathbb X}}
\newcommand{\Y}{{\mathbb Y}}

\newcommand{\sA}{{\mathcal A}}
\newcommand{\sB}{{\mathcal B}}
\newcommand{\sC}{{\mathcal C}}
\newcommand{\sD}{{\mathcal D}}
\newcommand{\sE}{{\mathcal E}}
\newcommand{\sF}{{\mathcal F}}
\newcommand{\sG}{{\mathcal G}}
\newcommand{\sH}{{\mathcal H}}
\newcommand{\sI}{{\mathcal I}}
\newcommand{\sJ}{{\mathcal J}}
\newcommand{\sK}{{\mathcal K}}
\newcommand{\sL}{{\mathcal L}}
\newcommand{\sM}{{\mathcal M}}
\newcommand{\sN}{{\mathcal N}}
\newcommand{\sO}{{\mathcal O}}
\newcommand{\sP}{{\mathcal P}}
\newcommand{\sQ}{{\mathcal Q}}
\newcommand{\sR}{{\mathcal R}}
\newcommand{\sS}{{\mathcal S}}
\newcommand{\sT}{{\mathcal T}}
\newcommand{\sU}{{\mathcal U}}
\newcommand{\sV}{{\mathcal V}}
\newcommand{\sW}{{\mathcal W}}
\newcommand{\sX}{{\mathcal X}}
\newcommand{\sY}{{\mathcal Y}}
\newcommand{\sZ}{{\mathcal Z}}


\newcommand{\Aff}{{\rm Aff}}
\newcommand{\Aut}{{\rm Aut}}
\newcommand{\an}{{\rm an}}
\newcommand{\alg}{{\rm alg}}
\newcommand{\Bd}{{\rm Band}}
\newcommand{\Cats}{{\rm Cats}}
\newcommand{\ch}{\textup{Ch}}
\newcommand{\Char}{{\rm char}}
\newcommand{\codim}{{\rm codim}}
\newcommand{\cont}{{\rm cont}}
\newcommand{\Cov}{\textup{Cov}}
\newcommand{\Crys}{{\rm Crys}}
\newcommand{\cts}{\textup{cts}}
\newcommand{\Div}{{\rm Div}}
\newcommand{\Dmod}{{\rm Dmod}}
\newcommand{\ed}{{\rm ed}}
\newcommand{\Ess}{{\rm EFin}}
\renewcommand{\et}{\textup{\'et}}
\newcommand{\ev}{\textup{ev}}
\newcommand{\Fdiv}{{\rm Fdiv}}
\newcommand{\FEt}{{\textup{F\UTF{00C9}t}}}
\newcommand{\Fib}{{\rm Fib}}
\newcommand{\FSets}{{\rm FSets}}
\newcommand{\Frac}{\operatorname{Frac}}
\newcommand{\FtAff}{{\rm FtAff}}
\newcommand{\Gal}{{\rm Gal}}
\newcommand{\height}{\textup{ht}}
\newcommand{\HOM}{{{\shH}\rm om}}
\newcommand{\Hom}{{\rm Hom}}
\newcommand{\iinf}{\textup{inf}}
\newcommand{\im}{{\rm Im}}
\newcommand{\Ker}{{\rm Ker}}
\newcommand{\LL}{\textup{L}}
\newcommand{\Loc}{{\rm Loc}}
\newcommand{\Max}{{\rm Max \ }}
\newcommand{\MIC}{\mbox{MIC}}
\newcommand{\Min}{{\rm Min \ }}
\newcommand{\NN}{\textup{N}}
\newcommand{\Mod}{\text{\sf Mod}}
\newcommand{\Noohi}{\textup{Noohi}}
\newcommand{\perf}{\textup{perf}}
\newcommand{\pet}{{\textup{pro\UTF{00E9}t}}}
\newcommand{\Pic}{{\rm Pic}}
\newcommand{\Rep}{\text{\sf Rep}}
\newcommand{\Res}{{\rm Res}}
\newcommand{\rank}{{\rm rank}}
\newcommand{\red}{{\rm red}}
\newcommand{\Spf}{\textup{Spf}}
\newcommand{\spe}{\textup{sp}}
\newcommand{\str}{\textup{str}}
\newcommand{\strat}{{\rm Str}}
\newcommand{\sym}{\text{Sym}}
\newcommand{\tp}{{\rm top}}
\newcommand{\Tr}{{\rm Tr}}
\newcommand{\trace}{{\rm Tr}}
\newcommand{\vect}{\text{\sf vect}}
\newcommand{\Vect}{\text{\sf Vect}}



 \makeatletter
 \providecommand\@dotsep{5}
 \makeatother

\maketitle

\begin{abstract}
In this paper, we study the maximal homotopy invariant Nisnevich subsheaves with transfers of the mod $p^m$ ramified \'etale motivic cohomology sheaves in positive characteristic $p>0$. We provide an explicit description of them in terms of the classical tame subgroups of the \'etale mod $p^m$ motivic cohomology groups of discrete valuation fields. We also establish a local version of the description. 
\end{abstract}


\section*{Introduction}

Let $k$ be a perfect field of positive characteristic $p>0$. 
\'Etale  motivic cohomology with $\Z/p^m$-coefficients on smooth varieties over $k$ is famously not $\A^1$-invariant and hence more difficult to handle than 
Zariski motivic cohomology. By a classical result of Geisser-Levine the part of \' etale motivic cohomology which is responsible  for the lack of $\A^1$-invariance can be identified with the ramified motivic cohomology sheaf: 
\[R^{n+1}\epsilon_*\Z/p^m(n)\simeq R^1\epsilon_*W_m\Omega^{n}_{\log}=: \calH^{n+1,n}_m,\]
where $\epsilon$ is the map from the \'etale to the Nisnevich site. For example, for a smooth $k$-variety $X$, the group 
$\calH^{1,0}_m(X)=H^1_{\et}(X,\Z/p^m\Z)$ is the group of $\Z/p^m\Z$-torsors over $X$ and  $\calH_m^{2,1}(X)=\Br(X)[p^m]$ is the 
$p^m$-torsion subgroup of the Brauer group of $X$. 

One problem stemming from the failure of $\A^1$-invariance is that for a geometric henselian discrete valuation field $L$ over $k$ with ring of integers $\calO_L$
there is no nice Gysin sequence which describes the quotient of $\calH^{n+1,n}_m(L)/\calH^{n+1,n}_m(\calO_L)$ in terms of the residue field $\kappa(L)$ of 
$L$. To remedy  the situation various authors \cite{Kato82}, \cite{Izh}, \cite{ABBvB}, \cite{Totaro22}, \cite{Otabe}, \cite{DiLP25} consider the
subgroup $\calH^{n+1,n}_{m,\tame }(L)$  which consists of those elements $a\in  \calH^{n+1,n}_m(L)$ which  restrict to zero on
the maximal tamely ramified extension $L^{\tame}$ of $L$. For this group it is shown that there exists a short exact Gysin sequence
\begin{equation*}
(*)\qquad 0\longrightarrow \calH^{n+1,n}_m(\calO_L)\longrightarrow \calH^{n+1,n}_{m,\tame}(L)\xrightarrow{~\partial~} \calH^{n, n-1}_m(\kappa(L))\longrightarrow 0. 
\end{equation*}

For a smooth $k$-variety $X$, denote by $\calH^{n+1,n}_{m, \tame}(X)$ the subgroup of $\calH^{n+1,n}_m(X)$ consisting of all sections $a$,
which restrict to an element in $\calH^{n+1,n}_{m,\tame}(L)$, under any map $\Spec L\to X$, with $L$ as above.  
The first main result of this note is

\begin{introthm}[{\rm cf.~Corollary \ref{cor:tame=h^0}}]\label{mainthm-int: global}
The functor $X\mapsto \calH^{n+1,n}_{m,\tame}(X)$ is the maximal $\A^1$-invariant Nisnevich subsheaf with transfers of $\calH^{n+1,n}_m$, i.e.,
\[ \calH^{n+1,n}_{m,\tame}(X)=\Hom_{\PST}(h_0(X), \calH^{n+1,n}_m),
\] 
see \S1 for notation.
\end{introthm}

To state the stronger local version, we first recall the motivic ramification filtration:
Let $F$ be any Nisnevich sheaf with transfers  and let $r$ be a positive integer. The subgroup 
$\widetilde{F}(\calO_L, \fm_L^{-r})$  consists of those elements $a\in F(L)$ such that there exists a smooth model $(Y,Z)$ of $\calO_L$, meaning that $Y$ is smooth and $Z$  is a smooth divisor on $Y$ 
and  the henselization of the local ring of $Y$ at the generic point of $Z$ is $\calO_L$,  there exists an element 
$\tilde{a}\in F(U)$, with $U=Y\setminus Z$, restricting to $a$, and there exists a compactification $(\overline{Y}, \overline{rZ}+\Sigma)$ 
of $(Y,rZ)$, see \eqref{eq:omegaCI-explicit}, with the property that for each smooth variety $S$ and for each integral closed subscheme $V\subset S\times \A^1\times U$ 
which is finite and surjective over $S\times \A^1$ and satisfies $\{\infty\}|_{\overline{V}^N}\ge (\overline{rZ}+\Sigma) |_{\overline{V}^N}$, where  $\overline{V}^N\to S\times \P^1\times\overline{Y}$ is the normalization of the closure of $V$, 
we have 
\[i_0^*V^*\tilde{a}=i_1^*V^*\tilde{a},\]
where $i_{\varepsilon}: \{\varepsilon\}\to \A^1$ denotes the closed immersion.
The sheaf $F$ is a reciprocity sheaf in the sense of Kahn-Saito-Yamazaki \cite{KSY22}, if for any $L$ as above the group $F(L)$ is the union of $ \widetilde{F}(\calO_L, \fm_L^{-r})$ for all $r$, see \cite{RS23}.

\begin{introthm}[{\rm cf.~Theorem \ref{cor:tame=h^0 local}}]\label{mainthm-int: local}
The sheaf $\calH^{n+1,n}_m$ is a reciprocity sheaf and 
\[
\widetilde{\calH}^{n+1,n}_m(\calO_L,\fm_L^{-1})\simeq H^{n+1,n}_{m,\tame}(L)
\] 
for any geometric henselian discretely valued field $L$ over $k$. 
\end{introthm}

Theorem \ref{mainthm-int: global} is a consequence of the local version  above as the sections of the  maximal $\A^1$-invariant subsheaf of $\calH^{n+1,n}_m$ over $X$,
are given by those sections $a\in \calH^{n+1,n}_m(X)$ which restrict to elements in $\widetilde{\calH}^{n+1,n}_m(\calO_L,\fm_L^{-1})$, see \cite{RS23}. 
In fact there is a more direct proof of Theorem \ref{mainthm-int: global} which does not require the full local result, see Corollary \ref{cor:tame=h^0}. 
Both results use that there is a natural surjection $W_m(\calO_L)\otimes_{\mathbb{Z}} (L^\times)^{\otimes n}\twoheadrightarrow \calH^{n+1,n}_{m,\tame}(L)$, see \cite{DiLP25}.
Moreover, for any reciprocity sheaf $F$ there is a short exact sequence induced by a Gysin triangle, see \cite{BRS22}, 
\[0\longrightarrow F(\calO_L)\longrightarrow \widetilde{F}(\calO_L,\fm_L^{-1})\xrightarrow{~\partial~} \underline{\Hom}_{\PST}(\G_m, F)(\kappa(L))\longrightarrow 0.\]
The main point in the proof of Theorem \ref{mainthm-int: local} is to show that for $F=\calH^{n+1,n}_m$ the above sequence coincides (up to a choice of sign in the definition $\partial$)
with the sequence $(*)$.

\begin{ack}
The authors would like to express their gratitude to Takao Yamazaki for having fruitful discussions.  
The first named author was supported by JSPS KAKENHI Grant Number JP24K16894.
The third named author would like to thank \emph{Bergische Universit\"at
Wuppertal} for its
hospitality during his stay in August 2026 and was partially supported by the General Program of the
National Natural Science Foundation of China (Grant No.~12671059) and the
Guangdong Basic and Applied Basic Research Foundation (Grant
No.~2025A1515012175).
\end{ack}


\section{Notation and Conventions}\label{sec:preliminaries}

Throughout this paper, we work over a fixed perfect base field $k$ of positive characteristic $p>0$. 
We denote by $\Sm$ the category of smooth separated schemes of finite type over $k$, by
$\Cor$ the category of finite correspondences and  by  $\PST$  and $\NST$ the category of  presheaves with transfers and the category of Nisnevich sheaves 
with transfers, respectively, see \parencite{MVW06}. 
For any $X\in\Cor$, we denote by $\Z_{\tr}(X)\in\PST$ the representable object associated to $X$, i.e.\,
\[
\Z_{\tr}(X)\coloneqq\Cor(-,X).
\]
Furthermore, we define the quotient $h_0(X)$ of $\Z_{\tr}(X)$ to be
\[
h_0(X)\coloneqq\Cok\left(\Cor(-\times\A^1,X)\xrightarrow{i_0^*-i_1^*}\Z_{\tr}(X)\right),
\]
where we put $i_{\varepsilon}\coloneqq \id_X\times\{\varepsilon\}\colon X\to\A^1_X$; 
see \cite[\S2, (V2)]{KOY22}. Let $\HI$ be the full subcategory of $\PST$ consisting of {\it $\A^1$-invariant} presheaves with transfers. The inclusion functor $\HI\hookrightarrow\PST$ admits a right adjoint $h^0$, which is given by 
\begin{equation}\label{eq:h0}
h^0(F)(X)=\Hom_{\PST}(h_0(X),F),
\end{equation}
for $F\in\PST$, $X\in\Sm$. For any $F\in\PST$, the subobject $h^0(F)$ of $F$ is
called the {\it maximal $\A^1$-invariant subobject} for $F$; 
see \cite[\S2,(V3)]{KOY22}.

\section{Mod $p^m$ motivic cohomology groups and Tame subgroups}
\label{sec:tame-subgroups}

Throughout, $m\geq1$ and $n\geq0$. The sheaves $W_m\Omega^n$
denote the absolute de Rham--Witt sheaves on $\Sm$, see \cite{Ill79}; we set $W_m\Omega^{-1}=0$. 
For an element $u$ of a $k$-algebra $R$, let
$[u]\in W_m(R)$ be its Teichm\"uller representative; when $u$
is invertible, set $\dlog[u]=[u]^{-1}d[u]$. 

Recall that  we have the natural short exact sequences of \'etale sheaves  with transfers
\begin{equation}\label{eq:log dRW}
\xymatrix{
    0\ar[r]&W_m\Omega^n_{\log}\ar[r]&W_m\Omega^n\ar[r]^-{F-1}&W_m\Omega^n/dV^{m-1}\Omega^{n-1}\ar[r]&0;
}
\end{equation}
see \cite[p.779, Lemme 2]{CSS83}, \cite[Proposition 2.8]{Shi07} for the exactness on $X_{\et}$,  $X\in \Sm$, and  see
\cite[Lemma 7.7]{RS23}, \cite[11.1(5)]{BRS22} for the compatibility with the transfer structure.

Therefore, the presheaf $H^{n+1,n}_m\coloneqq H^1_{\et}(-,W_m\Omega^{n}_{\log})$ on $\Sm$ admits a structure of a presheaf with transfers, and we obtain the exact sequence in $\PST$:
\begin{equation}\label{eq:H^{2,1} seq}
    \resizebox{.92\textwidth}{!}{\xymatrix{
    0\ar[r]&W_m\Omega^{n}_{\log}\ar[r]&W_m\Omega^n\ar[r]^-{F-1}&W_m\Omega^n/dV^{m-1}\Omega^{n-1}\ar[r]^-{\delta}&H^{n+1,n}_m\ar[r]&H_\et^1(-,W_m\Omega^n).
}}
\end{equation}
By taking the Nisnevich sheafification, we obtain an exact sequence in $\NST$: 
\begin{equation}\label{eq:calH^{n+1,n} seq}
\xymatrix{
    0\ar[r]&W_m\Omega^n_{\log}\ar[r]&W_m\Omega^n\ar[r]^-{F-1}&W_m\Omega^n/dV^{m-1}\Omega^{n-1}\ar[r]^-{\delta}&\calH^{n+1,n}_m\ar[r]&0,
}
\end{equation}
where we write 
\begin{equation}\label{eq:calH^{n+1,n}}
\calH^{n+1,n}_m\coloneqq a_{\Nis}(H^{n+1,n}_m)
\end{equation}
for the Nisnevich sheaf associated with $H^{n+1,n}_m\in\PST$. 
Note that the vanishing of the Nisnevich sheaf associated with
$H_\et^1(-,W_m\Omega^n)$ is a consequence of the fact that $H_\et^{1}(X,W_m\Omega^n_X)=0$ for any affine scheme $X$ over $k$.


Throughout, we put
\begin{equation}\label{eq:def of Phi}
\Phi\coloneqq \{\text{henselian discrete valuation fields of geometric type over $k$}\} 
\end{equation}
as considered in \cite[Definition 4.1(1)]{RS23}. By definition, for any $L\in\Phi$, there exist a smooth scheme $X\in\Sm$
and a codimension-one point $x\in X^{(1)}$ such that
$\calO_L=\calO_{X,x}^h$ and $L=\Frac(\calO_L)$. Following \cite[\S2.6]{RS23},
for $F\in\PST$ and a filtered colimit $A=\varinjlim_i A_i$ of smooth
$k$-algebras of finite type, we write $F(A)\coloneqq\varinjlim_i
F(\Spec A_i)$.

Recall from \cite[Theorem 3]{Kato82}, \cite{Izh}, \cite[Definition 3.1]{ABBvB}, \cite[\S4]{Totaro22}, \cite[Definition 5.4]{DiLP25} that for any $L\in\Phi$, the {\it tame subgroup} $H^{n+1,n}_{m,\tame}(L)$ of $H^{n+1,n}_m(L)$ is defined to be 
\begin{equation}\label{eq:tame sub}
\begin{aligned}
H^{n+1,n}_{m,\tame}(L)&\coloneqq\Ker\left(H^{n+1,n}_m(L)\to H^{n+1,n}_m(L^{\ur})\right)\\
                      &=\Ker\left(H^{n+1,n}_m(L)\to
                      H^{n+1,n}_m(L^{\tame})\right)
\end{aligned}
\end{equation}
where $L^{\ur}$ (respectively $L^{\tame}$) is the maximal unramified (respectively tamely ramified) extension of $L$, and the second identification is due to the fact that $H^{n+1,n}_m$ is a $p$-primary torsion group (cf.\, \cite[Remark 3.4]{ABBvB}, \cite[Remark 4.1]{Totaro22}).

For any ${\bf a}=(a_0,\dots,a_{m-1})\in W_m(L)$ and $b_1,\dots,b_n\in L^{\times}$, we denote by 
\begin{equation}\label{eq:symbol-notation}
[{\bf a},b_1,\dots,b_n\}\in H^{n+1,n}_m(L)
\end{equation}
the image of the differential form ${\bf a}\dlog[b_1]\cdots\dlog[b_n]\in W_m\Omega^n_L$ via the quotient map $W_m\Omega^n_L\twoheadrightarrow H^{n+1,n}_m(L)$ from (\ref{eq:calH^{n+1,n} seq}).  
The group $H^{n+1,n}_m(L)$ then has the following description 
\begin{equation}\label{eq:description of H^{n+1,n}}
H^{n+1,n}_m(L)=W_m(L)\otimes (L^{\times})^{\otimes n}/I,
\end{equation}
where $I$ is the subgroup generated by elements of the following forms:
\begin{itemize}
    \item
\(\displaystyle
 [{\bf a},b_1,\dots,b_n\}
 \quad\text{with }b_i=b_j\text{ for some }i\neq j;
\)
\item 
\(\displaystyle
 [V^j([b_1]),b_1,b_2,\dots,b_n\}
 \quad\text{for some $j\in [0,m-1]$};
\)
\item 
\(\displaystyle
 [\varphi({\bf a}),b_1,\dots,b_n\}
 -[{\bf a},b_1,\dots,b_n\},
\)
\end{itemize}
where $\varphi\colon W_m(L)\to W_m(L)$ is induced by the Frobenius by functoriality; see \cite[\S5.1]{DiLP25}.

Moreover, the tame subgroup $H^{n+1,n}_{m,\tame}(L)$ from (\ref{eq:tame sub}) can be described as follows: 
\begin{equation}\label{eq:description of tame sub}
H^{n+1,n}_{m,\tame}(L)=\langle\, [{\bf a},b_1,\dots,b_n\}\,|\,{\bf a}\in W_m(\calO_L),\,b_1,\dots,b_n\in L^{\times}\,\rangle;
\end{equation}
see \cite[Theorem 4.3]{Totaro22}, \cite[Proposition 5.5]{DiLP25}.

According to \cite[Definition 3.2]{ABBvB}, \cite[Theorem 4.3]{Totaro22}, \cite[Proposition 5.6]{DiLP25}, the tame subgroup fits into a split short exact sequence
\begin{equation}\label{eq:tame}
\xymatrix{
0\ar[r]&H^{n+1,n}_m(\kappa(L))\ar[r]^-{i_L}&H^{n+1,n}_{m,\tame}(L)\ar[r]^-{\partial_L}&H^{n,n-1}_m(\kappa(L))\ar[r]&0,
}
\end{equation}
where the injection $i_L$ is given by $H^{n+1,n}_m(\kappa(L))=H^{n+1,n}_m(\calO_L)\subseteq H^{n+1,n}_{m,\tame}(L)$; if $\pi\in\calO_L$ is a uniformizer, the residue map $\partial_L$ can be characterized by the condition that 
\[
\partial_L([{\bf a},\pi,b_2,\dots,b_n\})=[\overline{{\bf a}},\overline{b}_2,\dots,\overline{b}_n\}
\] 
where $\overline{{\bf a}}\in W_m(\kappa(L)),\overline{b}_j\in\kappa(L)$ are the reductions of ${\bf a}\in W_m(\calO_L)$, $b_j\in\calO_L^{\times}$ respectively.

We extend the definition of tame subgroup to obtain the  subpresheaf $\calH^{n+1,n}_{m,\tame}$ of $\calH^{n+1,n}_m$, which is defined by
\begin{equation}\label{eq:tame global}
\calH^{n+1,n}_{m,\tame}(X)\coloneqq  \Ker\left(\calH_m^{n+1,n}(X)\longrightarrow
 \prod_{\rho}\frac{H_m^{n+1,n}(L)}{H_{m,\tame}^{n+1,n}(L)}\right),
\end{equation}
for any $X\in\Sm$, where $\rho\colon \Spec L\to X$ ranges over all $k$-morphisms into $X$ from any $L\in\Phi$.

For an arbitrary field $K$ over $k$,  
we define the subgroup, denoted by $H^{n+1,n}_{m,\tame\,\text{/}\,\bbP^1_K}(K(t))$, of $H^{n+1,n}_m(K(t))$ to be
\begin{equation}\label{eq:def tame over P^1} 
H^{n+1,n}_{m,\tame\,\text{/}\,\bbP^1_K}(K(t))\coloneqq\Ker\left(H^{n+1,n}_m(K(t))\longrightarrow\prod_{x\in(\bbP^1_K)^{(1)}}\frac{H^{n+1,n}_m(K(t)_x)}{H^{n+1,n}_{m,\tame}(K(t)_x)}\right), 
\end{equation}
where we set $K(t)_x\coloneqq\Frac(\calO_{\bbP^1_K,x}^h)$ for any $x\in
(\bbP^1_K)^{(1)}$. 
This tame subgroup is considered and studied by many authors (see \cite{Izh}, \cite[Theorem 4.4]{Totaro22}, \cite[\S7]{DiLP25}). 
According to \cite[Theorem 7.1]{DiLP25} (see \cite[Theorem 4.4(2)]{Totaro22} for the case of $m=1$), 
this subgroup fits into the exact sequence
\begin{equation}\label{eq:tame over P^1}
    \resizebox{.9\textwidth}{!}{
\xymatrix{
    0\ar[r]&H^{n+1,n}_m(K)\ar[r]&H^{n+1,n}_{m,\tame\,\resizebox{.55cm}{!}{$\text{/}\,\P^1_{K}$}}(K(t))\ar[rr]^-{(\partial_{K(t)_x})_x}&&\bigoplus_{x\in(\A^1_K)^{(1)}}H^{n,n-1}_m(\kappa(x))\ar[r]&0.
}}
\end{equation}

\begin{prop}\label{prop:tame in h^0}
The presheaf $\calH^{n+1,n}_{m,\tame}$ is an $\A^1$-invariant subpresheaf with transfers of $\calH^{n+1,n}_m$. In particular, 
with the notation from \eqref{eq:h0} we have $\calH^{n+1,n}_{m,\tame}\subseteq h^0(\calH^{n+1,n}_m)$. 
\end{prop}

 \begin{proof}
 The last assertion follows from the first  by maximality of $h^0(\calH^{n+1,n}_m)$, see \S\ref{sec:preliminaries}. Let us prove the first assertion. First let us prove that $\calH^{n+1,n}_{m,\tame}\in\PST$. Let $X,Y\in\Sm$ and $V\in\Cor(X,Y)$ a finite prime correspondence. Let $a\in\calH^{n+1,n}_{m,\tame}(Y)$ and $\rho\colon\Spec L\to X$ any $k$-morphism with $L\in\Phi$. We need to show that 
 \begin{equation}\label{eq:tame in h^0}
 \rho^*V^*a\in H^{n+1,n}_{m,\tame}(L).
 \end{equation}
 As explained in \cite[Proof of Proposition 4.7]{RS23}, we have $(\Spec L\times_XV
)_{\red}=\coprod_i\Spec L_i$ with $L_i/L$ a finite extension, and 
 \[
 \rho^*V^*a=\sum_im_if_{i*}\rho_i^*a\in H^{n+1,n}_m(L),
 \]
 where the $m_i\ge 1$ are some multiplicities;  $f_i\colon\Spec L_i\to\Spec L$ are the induced morphisms; $\rho_i\colon\Spec L_i\to V\to Y$ are the compositions. 
\[
\xymatrix{
    \Spec L_i^{\ur}\simeq\Spec E_{ij}\ar[r]^-{g_{ij}}\ar[d]_{f_{ij}}&\Spec L_i\ar[r]\ar[d]_{f_i}\ar@/^5mm/[rr]^{\rho_i}&V\ar[r]\ar[d]&Y\\
\Spec L^{\ur}\ar[r]&\Spec L\ar[r]_{\rho}&X
}
\]
Noticing that $\rho_i^*a\in H^{n+1,n}_{m,\tame}(L_i)$ and 
that $L_i\otimes_LL^{\ur}\simeq\prod_{j=1}^{[\kappa(L_i)\colon
\kappa(L)]_{\sep}} E_{ij}$, where $E_{ij}\simeq L_i^\ur$ as an $L_i$-algebra. Set
$g_{ij}\colon\Spec E_{ij}\to\Spec L_i$ and
$f_{ij}\colon\Spec E_{ij}\to\Spec L^{\ur}$
the natural projections. Since
$g_{ij}^*(\rho_i^*a)=(\rho_i^*a)|_{L_i^{\ur}}=0$, we have
\[
    (\rho^*V^*a)|_{L^{\ur}}=\sum_{i,j}m_i(f_{ij})_{*}g_{ij}^*(\rho_i^*a)=0.
 \]
This proves (\ref{eq:tame in h^0}), hence $\calH^{n+1,n}_{m,\tame}\in\PST$.

It remains to show the $\A^1$-invariance of $\calH^{n+1,n}_{m,\tame}$. Let $X\in\Sm$. 
We need to show that the map
\[
\mathord{\pr}_X^*\colon\calH^{n+1,n}_{m,\tame}(X)\longrightarrow \calH^{n+1,n}_{m,\tame}(\A^1_X)
\]
induced by the projection $\mathord{\pr}_X\colon\A^1_X\to X$ is bijective. If
$i_0\colon X\hookrightarrow\A^1_X$ denotes the zero section, we have $\mathord{\pr}_X\circ i_0=\id_X$, hence  the map $\mathord{\pr}_X^*$ is injective. Therefore, it suffices to show that it is surjective. We may assume that $X$ is connected.  
Let $a\in \calH^{n+1,n}_{m,\tame}(\A^1_X)$. For any $x\in
(\bbP^1_{k(X)})^{(1)}$, let \(\widetilde{\rho}_x\colon\Spec k(X)(t)_x\to\Spec k(X)(t)\to
\A^1_{k(X)}\hookrightarrow\A^1_X\) be the corresponding henselian dvf point. 
Note that 
\[
\widetilde{\rho}_x^*a\in H^{n+1,n}_m(\calO_{\bbP^1_{k(X)},x}^h)\subseteq H^{n+1,n}_{m,\tame}(k(X)(t)_{x})
\]
for every $x\neq\infty$, and 
\[
\widetilde{\rho}_{\infty}^*a\in H^{n+1,n}_{m,\tame}(k(X)(t)_{\infty}).
\] 
This together with the exact sequence (\ref{eq:tame over P^1}) for $K=k(X)$ implies that the
restriction $a|_{k(X)(t)}$ is in the
image of the map \[H^{n+1,n}_m(k(X))\to
H^{n+1,n}_{m,\tame\,\resizebox{.65cm}{!}{$\text{/}\,\P^1_{k(X)}$}}(k(X)(t))\subseteq\calH^{n+1,n}_m(k(X)(t)).\]
Suppose that $\beta\in \calH^{n+1,n}_m(k(X))$ is an element such that
$a|_{k(X)(t)}=\beta|_{k(X)(t)}$. Since the restriction map
$\lambda_{k(X)}\colon\calH^{n+1,n}_m(\A^1_{k(X)})\to\calH^{n+1,n}_m(k(X)(t))$ is injective, we have
\begin{equation}\label{eq:pullback equality}
    a'\coloneqq a|_{\A^1_{k(X)}}=\pr_{k(X)}^*\beta,
\end{equation}
where   
 $\pr_{k(X)}\colon \A^1_{k(X)}\to \Spec k(X)$ is the natural projection. 
We note that the map $\lambda_{k(X)}$, as well as the restriction map $\lambda_X\colon\calH^{n+1,n}_m(\A^1_X)\to H^{n+1,n}_m(k(X)(t))$, is injective, as follows, e.g., from Proposition \ref{prop:calH in RSC} below together with \cite[Theorem 6 (2)]{KSY16} and \cite[Corollary 3.2.3]{KSY22}. 
Set $b\coloneqq i_0^*a\in
\calH^{n+1,n}_{m,\tame}(X)$. Pulling back \eqref{eq:pullback equality} along
the zero section $\Spec k(X)\to\A^1_{k(X)}$ gives $b|_{k(X)}=\beta$. 
Since
\[\lambda_X(\pr_X^*b)=(\pr_{k(X)}^*(b|_{k(X)}))|_{k(X)(t)}=(\pr_{k(X)}^*\beta)|_{k(X)(t)}=a'|_{k(X)(t)}=\lambda_X(a),\] 
by the injectivity of $\lambda_X$, we have $\pr_X^*b=a$ as desired. 
\end{proof}

\section{Reciprocity sheaves}

A {\it modulus pair} $\calX=(X,D)$ is a separated and finite type scheme $X$ together with an effective Cartier divisor $D$ (possibly $D=0$) such that $U= X\setminus|D|\in\Sm$. 
A modulus pair $\calX$ is said to be {\it proper} if $X$ is proper over $k$. 
We denote by $\overline{\square}$ the proper modulus pair defined by
\[
\overline{\square}\coloneqq (\bbP^1_k,\infty).
\]
For any modulus pairs $\calX=(X,D)$ and $\calY=(Y,E)$, we define the modulus pair $\calX\otimes\calY$ to be
\[
\calX\otimes\calY\coloneqq (X\times Y,D\times Y+X\times E).
\]
We define the subgroup $\Cor(\calX,\calY)$ of the group  $\Cor(U,V)$ of finite correspondences from $U=X\setminus |D|$ into $V=Y\setminus |E|$ to be the subgroup generated by {\it admissible} prime correspondences, 
where a prime correspondence $W\in\Cor(U,V)$ is said to be {\it admissible} if it satisfies the inequality
\[
D|_{\overline{W}^N}\ge E|_{\overline{W}^N}\] 
on the normalization $\overline{W}^N$ of the closure of $W$ in $X\times Y$.

For a proper modulus pair $\calX=(X,D)$ with corresponding open $U=X\setminus|D|$, we define $h_0(\calX)\in\PST$ to be
\begin{equation}\label{eq:h_0(calX)}
h_0(\calX)(S)\coloneqq \Cok\left(\Cor(\overline{\square}\otimes(S,0),\calX)\xrightarrow{i_0^*-i_1^*}\Cor(S,U)\right)
\end{equation}
for any $S\in\Sm$, where we put $i_{\varepsilon}\coloneqq \id_S\times\{\varepsilon\}\colon S\to\mathbb P^1_S$.

\begin{defn}(cf.~\cite[Definition 3.2]{RS23})\label{def:RSC}
Let $F\in\PST$ and $U\in\Sm$. A section $a\in F(U)$ has {\it modulus} $\calX$ if $\calX=(X,D)$ is a proper modulus pair with $U=X\setminus|D|$ and the corresponding Yoneda map 
$a\colon\Z_\tr(U)\to F$ factors through $h_0(\calX)$.

Moreover, $F\in\PST$ is said to be a {\it reciprocity presheaf} if for any $U\in\Sm$, any section $a\in F(U)$ has a modulus. We denote by $\mathbf{RSC}$ the full subcategory of $\PST$ consisting of reciprocity presheaves and set $\RSC\coloneqq \mathbf{RSC}\cap\NST$. The objects of $\RSC$ are called {\it reciprocity sheaves}. 
\end{defn}

\begin{prop}\label{prop:calH in RSC}
The Nisnevich sheaf with transfers $\calH^{n+1,n}_m$ is a reciprocity sheaf in this sense. 
\end{prop}

\begin{proof}
Indeed, $W_m\Omega^n\in\RSC$ by
\cite[Corollary~3.2.5(3)]{KSY22}; see also \cite[\S11.1(4)]{BRS22}.
The category $\RSC$ is closed under quotients in $\NST$ by
\cite[Theorem 0.1]{Saito20}, \cite[\S1.6]{BRS22}. Hence $W_m\Omega^n/dV^{m-1}\Omega^{n-1}$ is in $\RSC$,
and \eqref{eq:calH^{n+1,n} seq} identifies $\calH^{n+1,n}_m$ with
the cokernel in $\NST$ of
$F-1\colon W_m\Omega^n\to W_m\Omega^n/dV^{m-1}\Omega^{n-1}$.
It follows that $\calH^{n+1,n}_m\in\RSC$ for all $m\geq1$ and
$n\geq0$; cf.~\cite[\S11.1(5)]{BRS22}.
\end{proof}

Recall from \cite{KMSY21}, that  $\MCor$ denotes the category whose objects are the modulus pairs and whose morphisms are given by the subgroup $\MCor(\calX,\calY)$ of $\Cor(\calX,\calY)$ 
consisting of admissible correspondences from $\calX$ to $\calY$ whose closure in $X\times Y$  is proper over $X$. 
There exists a  functor
\[\underline{\omega}\colon \MCor\longrightarrow\Cor, \quad \calX=(X,D)\longmapsto X\setminus|D|.\]

We denote by $\MPST$ 
the category of presheaves on $\MCor$.
The left Kan extension of the induced restriction functor 
$\underline{\omega}^*\colon \PST\to\MPST$ 
is denoted by $\underline{\omega}_!\colon\MPST\to\PST$.  
It is exact and given by  
\begin{equation}\label{eq:omega_bar_!}
\underline{\omega}_!H(X)\simeq H(X,0), \quad H\in\MPST,\, X\in\Cor .
\end{equation}

For any $G\in\MPST$ and $\calX=(X,D)\in\MCor$, we define the presheaf $G_{\calX}$ on the category $X_{\et}$ of \'etale maps $V\to X$ to be
\begin{equation}\label{eq:def G_calX}
G_{\calX}\colon X_{\et}\ni V\longmapsto G_{\calX}(V)\coloneqq G(V,D|_V).
\end{equation}
We say that $G$ is a \textit{Nisnevich sheaf} if for any $\calX\in\MCor$, the presheaf $G_{\calX}$ is a sheaf in the Nisnevich topology on $X$ (see \cite[\S1.2]{BRS22}). 
We denote by $\MNST$ the full subcategory of $\MPST$ consisting of objects which are Nisnevich sheaves in this sense. 

We denote by $\CI^{\tau,\sp}_{\Nis}$ the full subcategory of $\MNST$ consisting of the {\it $\overline{\square}$-invariant} modulus sheaves with transfers,
which are semi-pure and have $M$-reciprocity, see \cite[Definitions 1.12, 1.26, and 1.28]{Saito20}. The restriction of  $\underline{\omega}_!$ to $\CI^{\tau,\sp}_{\Nis}$ induces
an essentially surjective  functor $ \underline{\omega}_!: \CI^{\tau,\sp}_{\Nis}\to \RSC$ which has  a right adjoint  
\begin{equation}\label{eq:omega CI tau}
\underline{\omega}^{\CI}\colon \RSC\longrightarrow\CI^{\tau, \sp}_{\Nis},
\end{equation}
satisfying, see, e.g., \cite[(1.13)]{MS23},
\begin{equation}\label{eq:omega CI RSC}
\underline{\omega}_!\underline{\omega}^{\CI}(F)=F.
\end{equation}
Explicitly, for  $\calX=(X,D)$ with $U=X\setminus|D|$ we have
\begin{equation}\label{eq:omegaCI-explicit}
\underline{\omega}^{\CI}(F)(\calX)= \varinjlim_{\calY\in\mathbf{Comp}(\calX)}\left\{a\in F(U)\mid a \text{ has modulus }\calY \text{ in the sense of Def. \ref{def:RSC}}\right\}, 
\end{equation}
where $\mathbf{Comp}(\calX)$ is the category of proper modulus pairs $\calY=(Y, E+\Sigma)$ such that $Y\setminus|\Sigma|=X$ 
and $E|_{X}=D$ together with morphisms which map to the identity in $\MCor(\calX,\calX)$.
Following the notation from \cite{RS23},  we set 
\begin{equation}\label{eq:tilde F}
\widetilde{F}\coloneqq \underline{\omega}^{\CI}(F)\in \CI^{\tau, \sp}_{\Nis}.
\end{equation}
Moreover, for any $L=\Frac(\calO_{X,x}^h)\in\Phi$ (see (\ref{eq:def of Phi})) and any $n\in\N^+$, we put
\begin{equation}\label{eq:tilde F L}
\widetilde{F}(\calO_L,\fm_L^{-n})\coloneqq \varinjlim_V\widetilde{F}(V,nD_x),
\end{equation}
where $V\to X$ ranges over pointed \'etale neighborhoods of $x$
inducing an isomorphism on residue fields, and $D_x$ is the
closure of the distinguished point in $V$. We shrink these
neighborhoods so that $D_x$ is a smooth divisor.

\begin{prop}\label{prop:h^0 motivic cond}
The maximal $\A^1$-invariant subsheaf of $\calH^{n+1,n}_m$ is given by  
\begin{equation}\label{eq:h^0 motivic cond}
h^0(\calH^{n+1,n}_m)(X)=\bigcap_{\rho}\left\{a\in \calH^{n+1,n}_m(X)\,\bigl|\,\rho^*a\in \widetilde{\calH}^{n+1,n}_m(\calO_L,\fm_L^{-1})\right\}, \quad X\in\Sm,
\end{equation}
where $\rho$ ranges over all maps $\rho\colon\Spec L\to X$ with $L\in\Phi$. 
\end{prop}

\begin{proof}
This follows from \cite[Definition 4.14 and Corollary 4.32]{RS23}. 
\end{proof}

\section{The residue map for reciprocity sheaves}\label{sec:residue for RSC}

\begin{defn}(cf.~\cite[Definition 4.4 and (9.1.3)]{BRS22})\label{def:twist}
For any $G\in\CI^{\tau,\sp}_{\Nis}$, we define $\gamma^nG\in\CI^{\tau,\sp}_{\Nis}$ for $n\ge 0$ recursively by 
\[
\gamma^0G\coloneqq G,\quad\gamma G\coloneqq \gamma^1G\coloneqq \underline{\Hom}_{\MPST}(\underline{\omega}^*\G_m,G),\quad \gamma^nG\coloneqq \gamma(\gamma^{n-1}G).
\]
On the other hand, for any $F\in\RSC$, we define $\gamma^nF\in\RSC$ for $n\ge 0$ recursively by 
\[
\gamma^0F\coloneqq F,\quad\gamma F\coloneqq \gamma^1F\coloneqq \underline{\Hom}_{\PST}(\G_m,F),\quad \gamma^nF\coloneqq \gamma(\gamma^{n-1}F).
\]
\end{defn}

By tensor-Hom adjunction and the Yoneda lemma, for every $\sX\in\MCor$, we have: \[
    \resizebox{\textwidth}{!}{\(\underline{\Hom}_{\MPST}(\underline{\omega}^{*}\G_m,G)(\sX)
=
\Hom_{\MPST}
\bigl(\mathbb Z_{\tr}(\sX)\otimes \underline{\omega}^{*}\G_m,G\bigr)
\simeq
\Hom_{\MPST}
\bigl(\underline{\omega}^{*}\G_m,G(\sX\otimes-)\bigr)\)},
\] 
where we put $\mathbb Z_{\rm tr}(\sX):=\MCor(-,\sX)\in\MPST$. 
Concretely, for a fixed object $\sX\in\MCor$, a section of
$\gamma G$ on $\sX$ is a family of group homomorphisms
\begin{equation}\label{eq: description of gamma by families}
    \phi_{\sX,\sY}\colon \G_m(Y\setminus |D|)\arr G(\sX\otimes
    \sY),\quad \sY\coloneqq(Y,D)\in \MCor,
\end{equation}natural in $\sY$ with respect to modulus correspondences.

By \cite[Proposition 2.10]{MS23}, \cite[(9.1.4)]{BRS22}, for any $G\in\CI^{\tau,\sp}_{\Nis}$, we have
\begin{equation}\label{eq:twist CI RSC}
\gamma^n\underline{\omega}_!G=\underline{\omega}_!\gamma^nG\in\RSC.
\end{equation}

For sheaves in $\CI^{\tau,\sp}_{\Nis}$, Binda, R\"ulling, and Saito established in \cite[Theorem
7.16]{BRS22} the following Gysin sequence: 

\begin{thm}\label{thm:Gysin}
Let $G \in \CI_{\Nis}^{\tau,\sp}$ and let $\calX = (X, D) \in \MCor$. Suppose that $\calX$ is a log smooth modulus pair, i.e.\ $X\in\Sm$ and $D$ is a simple normal crossing divisor on $X$. Let $i \colon Z \hookrightarrow X$ be a smooth closed subscheme of codimension $j$ intersecting $D$ transversally, and set $\sZ = (Z, D_{|Z})$. Then there is a canonical distinguished triangle in $D(X_{\Nis})$:
\begin{equation*}
   i_* \gamma^j G_{\sZ}[-j] \xrightarrow{g_{Z/\calX}} G_{\calX} \longrightarrow R\rho_* G_{(\tilde{X}, D_{|\tilde{X}} + E)} \longrightarrow i_* \gamma^j G_{\sZ}[-j+1],
\end{equation*}
where $\rho \colon \tilde{X} \to X$ is the blow-up of $X$ along $Z$ and $E = \rho^{-1}(Z)$.
\end{thm}

Let $L\in\Phi$ (see (\ref{eq:def of Phi})). Thus there exist a smooth scheme $X\in\Sm$
and a codimension-one point $x\in X^{(1)}$ such that
$\calO_L=\calO_{X,x}^h$ and $L=\Frac(\calO_L)$. Set $K\coloneqq
\kappa(x)$ and $Z$ the closure of $x$ (with the reduced closed subscheme structure). Shrinking $X$ along $x$ if necessary, we
may assume that $Z$ is smooth.

Fix $m\geq1$ and $n\geq0$.
As $\calH_m^{n+1,n}\in\RSC$, by Proposition \ref{prop:calH in RSC}, we have
$G\coloneqq \widetilde{\calH}_m^{n+1,n}\in\CI_{\Nis}^{\tau,\sp}$, see \eqref{eq:tilde F}. 
Taking $D=0$, $j=1$, and $i\colon Z\hookrightarrow X$, the
blow-up $\rho$ is the identity, and
Theorem \ref{thm:Gysin} gives an exact sequence of Nisnevich sheaves on $X_{\Nis}$:
\begin{equation}\label{eq:Gysin sequence for H^{n+1,n}}
    0\longrightarrow G_{(X,0)} \longrightarrow G_{(X, Z)} \xrightarrow{\partial_{\calH_{m}^{n+1,n}}} i_* \gamma G_{(Z,0)}\longrightarrow 0.
\end{equation}

For $m\geq1$ and $n\geq0$, denote by
\begin{equation}\label{eq: the quotient map}
 q_m^n\colon W_m\Omega^n\twoheadrightarrow\calH_m^{n+1,n}
\end{equation}
the composite quotient map in \eqref{eq:calH^{n+1,n} seq}; we use the convention $\Omega^{-1}=0$. 
For $m,n\geq1$, write
\begin{equation}\label{eq:phi^1_m}
 \phi_m\colon W_m\Omega^{n-1}\xrightarrow{~\simeq~}\gamma W_m\Omega^n
\end{equation}
for the canonical contraction isomorphism of
\cite[Theorem~11.8(1)]{BRS22}. We retain the notation $\phi$
of loc.\ cit., adding the Witt length $m$ and suppressing
the degree $n$.

\begin{lem}\label{lem:twist}\label{lem:Witt-contraction}
For all $m,n\geq1$, the contraction isomorphism $\phi_m$
induces an isomorphism in $\RSC$
\begin{equation}\label{eq:lem twist}
 \overline\phi_m\colon \calH_m^{n,n-1}\xrightarrow{~\simeq~}
 \gamma\calH_m^{n+1,n}
\end{equation}
satisfying 
$\gamma(q_m^n)\circ\phi_m
 =\overline\phi_m\circ q_m^{n-1}$.
In particular, there is a natural isomorphism of Nisnevich
sheaves on $Z$:
\[
 (\gamma\widetilde{\calH}_m^{n+1,n})_{(Z,0)}
 \simeq(\calH_m^{n,n-1})_Z.
\]
For $n=0$, we have $\gamma\calH_m^{1,0}=0$.
\end{lem}

\begin{proof}
Contraction is exact on $\RSC$ by \cite[Lemma~9.2]{BRS22}.
Applying it to \eqref{eq:calH^{n+1,n} seq} gives
\begin{equation}\label{eq:gamma Gysin}
 \gamma W_m\Omega^n\xrightarrow{\gamma(F-1)}
 \gamma(W_m\Omega^n/dV^{m-1}\Omega^{n-1})\longrightarrow
 \gamma\calH_m^{n+1,n}\longrightarrow0.
\end{equation}
The canonical isomorphisms (\ref{eq:phi^1_m})
identify $\gamma W_m\Omega^n$ with $W_m\Omega^{n-1}$ for
$n\geq1$ and give $\gamma W_m\calO=0$.
Their compatibility with $d$ and $V$, stated in
\cite[(11.8.2)]{BRS22}, and exactness of $\gamma$ identify
\[
 \gamma(dV^{m-1}\Omega^{n-1})\simeq dV^{m-1}\Omega^{n-2},\qquad
 \gamma(W_m\Omega^n/dV^{m-1}\Omega^{n-1})
 \simeq W_m\Omega^{n-1}/dV^{m-1}\Omega^{n-2}.
\]
For $n=1$, the first identification uses
$\gamma\calO=0$ and $dV^{m-1}\Omega^{-1}=0$.
The quotient-valued Frobenius in \eqref{eq:calH^{n+1,n} seq}
is induced by lifting along $R$ and applying $F$ modulo $dV^{m-1}\Omega^{n-1}$,
where
\[
 R\colon W_{m+1}\Omega^n\twoheadrightarrow W_m\Omega^n,
 \qquad F\colon W_{m+1}\Omega^n\to W_m\Omega^n.
\]
Compatibility with $R$ and $F$ in
\cite[(11.8.2)]{BRS22} therefore identifies its contraction
with the quotient-valued Frobenius in degree $n-1$.
Thus \eqref{eq:gamma Gysin} becomes
\[
 W_m\Omega^{n-1}\xrightarrow{F-1}
 W_m\Omega^{n-1}/dV^{m-1}\Omega^{n-2}\longrightarrow
 \gamma\calH_m^{n+1,n}\longrightarrow0.
\]
Comparison with \eqref{eq:calH^{n+1,n} seq} in degree $n-1$
gives \eqref{eq:lem twist}: the map induced by $\phi_m$
on the cokernels is $\overline\phi_m$, and its construction
gives the asserted compatibility with $q_m^{n-1}$ and
$\gamma(q_m^n)$. All these maps are morphisms in $\RSC$,
so this isomorphism is natural and compatible with transfers.

By \eqref{eq:omega_bar_!}, \eqref{eq:twist CI RSC}, and
\eqref{eq:omega CI RSC}, we have natural identifications
\[
\begin{aligned}
 (\gamma\widetilde{\calH}_m^{n+1,n})_{(Z,0)}
 &\simeq(\underline{\omega}_!\gamma
                  \widetilde{\calH}_m^{n+1,n})_Z\simeq(\gamma\underline{\omega}_!
                  \widetilde{\calH}_m^{n+1,n})_Z
 \simeq(\gamma\calH_m^{n+1,n})_Z.
\end{aligned}
\]
Together with \eqref{eq:lem twist}, these prove the assertion
on $Z$. Finally, the presentation \eqref{eq:calH^{n+1,n} seq}
in degree zero and $\gamma W_m\calO=0$ imply
$\gamma\calH_m^{1,0}=0$.
\end{proof}

Assume first that $n\geq1$. Let $I$ denote the filtered system
of pointed \'etale neighborhoods of $(X,x)$ inducing an
isomorphism on residue fields. For any $U\in X_\et$, we have
\[
    \begin{aligned}
        G_{(X,0)}(U)&=\calH_m^{n+1,n}(U),\\
        G_{(X,Z)}(U)&=\widetilde{\calH}_m^{n+1,n}(U,Z|_U),\\
        (i_*\gamma G_{(Z,0)})(U)&=\calH_m^{n,n-1}(U\times_X Z),
    \end{aligned}
\]
where the last identification is due to Lemma \ref{lem:twist}. 
Passing to the colimit along $I$ in
\eqref{eq:Gysin sequence for H^{n+1,n}}, we obtain the exact sequence:
\begin{equation}\label{eq: Gysin sequence for stalks of H}
    0 \longrightarrow \calH_m^{n+1,n}(\calO_L)
    \longrightarrow \widetilde{\calH}_m^{n+1,n}(\calO_L,\fm_L^{-1})
    \xrightarrow{\partial_{\mathrm{BRS}}} \calH_m^{n,n-1}(K) \longrightarrow 0,
\end{equation}
where $\partial_{\mathrm{BRS}}\coloneqq 
\overline\phi_m(K)^{-1}\circ\partial_{\calH_m^{n+1,n}}$. 
As $I$ is filtered this sequence is independent of the choice of the model $(X,x)$ of $\sO_L$. 
For $n=0$, the same construction and
Lemma~\ref{lem:twist} give
\[
 \calH_m^{1,0}(\calO_L)\xrightarrow{~\simeq~}
 \widetilde{\calH}_m^{1,0}(\calO_L,\fm_L^{-1}).
\]

\begin{cor}\label{cor:tame=h^0}
We have a natural identification $h^0(\calH^{n+1,n}_m)=\calH^{n+1,n}_{m,\tame}$ in $\PST$. 
\end{cor}

\begin{proof}
Fix $L\in\Phi$ and put $K=\kappa(L)$.
For $n\geq1$, pass to the filtered colimit of
\eqref{eq: Gysin sequence for stalks of H} over the finite
unramified extensions of $L$. Their valuation rings have
colimit $\calO_L^{\mathrm{sh}}$, with fraction field $L^{\ur}$
and residue field $K^{\sep}$.
The outer terms of the resulting sequence vanish: they are
the first \'etale cohomology groups of
$W_m\Omega^n_{\log}$ on $\Spec\calO_L^{\mathrm{sh}}$ and of
$W_m\Omega^{n-1}_{\log}$ on $\Spec K^{\sep}$,
respectively. Here Nisnevich sheafification does not change
these values, and first \'etale cohomology vanishes on a
strictly henselian local scheme. Hence the middle term also
vanishes. For $n=0$, the identification following
\eqref{eq: Gysin sequence for stalks of H} gives the same
vanishing. Consequently, for every $n\geq0$,
\[
 \widetilde{\calH}_m^{n+1,n}(\calO_L,\fm_L^{-1})
 \subseteq H_{m,\tame}^{n+1,n}(L).
\]
For $X\in\Sm$, it therefore follows from the definition \eqref{eq:tame global} together with Proposition~\ref{prop:h^0 motivic cond} that $h^0(\calH_m^{n+1,n})(X)\subseteq\calH_{m,\tame}^{n+1,n}(X)$.
The opposite inclusion follows from the last assertion of
Proposition~\ref{prop:tame in h^0}, proving the claim.
\end{proof}

\section{Residues of de Rham--Witt differential forms and Tame subgroups}
\label{sec:residue-comparison}

Let $X\in\Sm$ and $x\in X^{(1)}$. Shrink $X$ so that $Z=\overline{\{x\}}$ is a smooth divisor. Put
\[
 A=\calO^h_{X,x},\qquad L=\Frac(A),\qquad
 K=A/\fm_A=k(Z).
\]
For $m,n\geq1$, write
\[
 F=W_m\Omega^n,\qquad G=\widetilde{F}
   =\underline{\omega}^{\CI}(F).
\]
Recall that $F\in\RSC$, see the proof of Proposition \ref{prop:calH in RSC}, and  $G\in\CI_{\Nis}^{\tau,\sp}$, see \eqref{eq:tilde F}. 
Values on $A$ and $K$ are understood as filtered
colimits over pointed \'etale neighborhoods of $x$ and nonempty
open subschemes of $Z$, respectively. In particular, we have 
the natural inclusion $G(A,\fm_A^{-1})\subseteq F(L)=W_m\Omega_L^n$,
where the first inclusion comes from \eqref{eq:omegaCI-explicit} and the last equation comes from the fact that de Rham--Witt differential forms are compatible with filtered colimits.

The codimension-one case of Theorem \ref{thm:Gysin} gives an exact sequence
\begin{equation}\label{eq:Witt-Gysin-sequence}
 0\longrightarrow W_m\Omega_A^n
 \longrightarrow G(A,\fm_A^{-1})
 \xrightarrow{~\partial_F~}\gamma F(K)\longrightarrow0,
\end{equation}
where we use the identification $(\gamma G)(Y,0)=\gamma F(Y)$ for $Y\in\Sm$ obtained by (\ref{eq:omega_bar_!}), (\ref{eq:twist CI RSC}) and (\ref{eq:omega CI RSC}). 
Recall the contraction isomorphism from (\ref{eq:phi^1_m}) at the residue field $K$:
\begin{equation*}
 \phi_m(K)\colon W_m\Omega_K^{n-1}\xrightarrow{\ \simeq\ }\gamma F(K).
\end{equation*}

Choose a uniformizer $\pi\in A$ and a $k$-algebra section
\[
s\colon K\longrightarrow A
\] 
of reduction $A\twoheadrightarrow K$ induced by a Nisnevich local retraction to $Z$. Such a section exists after replacing the model $(X,x)$ by a pointed \'etale neighborhood. 
Indeed, the prescribed $\pi\in A$
descends to a pointed \'etale neighborhood of $x$. After shrinking
this neighborhood, we may assume that $X$ is affine and that
$Z=\mathop{\Div}\nolimits(\pi)$ is smooth and integral. Since $Z$ is
smooth over $k$, \cite[Lemma~7.14]{BRS22} applies and gives an
\'etale neighborhood of $Z$ with a retraction. Replacing $X$ by
this neighborhood, write
\[
 i\colon Z\hookrightarrow X,\qquad p\colon X\longrightarrow Z,
 \qquad p\circ i=\mathop{\id}\nolimits_Z
\]
for the resulting retraction. 
This replacement preserves the henselization $A$ and its residue
field $K$.

By abuse of notation we denote also by 
\[
s\colon W_m\Omega_K^{n-1}\longrightarrow W_m\Omega_A^{n-1}
\] 
the map on de Rham--Witt differential forms induced by $s$. 
Moreover, we define the map 
\[
\sigma_{s,\pi}\colon W_m\Omega^{n-1}_K\to W_m\Omega^n_L, \quad \eta\mapsto \sigma_{s,\pi}(\eta)\coloneqq s(\eta)\cdot \dlog[\pi].
\]
Let 
\[
\mathop{\Res}\nolimits_{s,\pi}\colon W_m\Omega_L^n\longrightarrow W_m\Omega_K^{n-1}
\]
be the right-normalized formal residue induced by
$L\hookrightarrow K((\pi))$ via $\widehat A\simeq K[[\pi]]$
from {\rm\cite[\S7.9]{RS23}}. This vanishes on $W_m\Omega_A^n$ and satisfies
$\mathop{\Res}\nolimits_{s,\pi}\circ\sigma_{s,\pi}=\id_{W_m\Omega_K^{n-1}}$.

\begin{prop}\label{prop:comparison}
With the above notation, we have
\begin{equation}\label{eq:Witt-modulus}
\sigma_{s,\pi}(W_m\Omega^{n-1}_K)\subseteq G(A,\fm_A^{-1});
\end{equation}
\begin{equation}\label{eq:partialF}
 \partial_F\circ\sigma_{s,\pi}=\phi_m(K).
\end{equation}
Moreover, we have a commutative diagram with exact rows:
\[
\xymatrix@C=1.7em@R=2.5em{
    0\ar[r]&W_m\Omega_A^n\ar[rr]\ar@{=}[d]&&
    G(A,\fm_A^{-1})\ar[rrr]^-{\mathop{\Res}\nolimits_{s,\pi}}\ar@{=}[d]&&&
    W_m\Omega_K^{n-1}\ar[r]\ar[d]^-{\phi_m(K)}&0\\
0\ar[r]&W_m\Omega_A^n\ar[rr]&&
G(A,\fm_A^{-1})\ar[rrr]^-{\partial_F}&&&
\gamma F(K)\ar[r]&0.
}
\]
In particular, the restriction of the formal residue map $\mathop{\Res}\nolimits_{s,\pi}$ to $G(A,\mm_A^{-1})$ is independent of the choice of $s,\pi$.
\end{prop}

\begin{proof}
The last assertions are an immediate consequence of  \eqref{eq:Witt-modulus} and \eqref{eq:partialF}. 
Indeed, by \eqref{eq:Witt-Gysin-sequence}, \eqref{eq:Witt-modulus} and \eqref{eq:partialF}, every
$\omega\in G(A,\fm_A^{-1})$ has a unique expression
$\omega=\alpha+\sigma_{s,\pi}(\eta)$ with
$\alpha\in W_m\Omega_A^n$ and $\eta:=\phi_m(K)^{-1}(\partial_F(\omega))\in W_m\Omega_K^{n-1}$.
This together, with the vanishing $\mathop{\Res}\nolimits_{s,\pi}(W_m\Omega^n_A)=0$ and the identification $\mathop{\Res}\nolimits_{s,\pi}\circ\sigma_{s,\pi}=\id_{W_m\Omega_K^{n-1}}$ recalled above, yields
\[
 \partial_F(\omega)=\phi_m(K)(\eta)=\phi_m(K)(\mathop{\Res}\nolimits_{s,\pi}(\sigma_{s,\pi}(\eta)))
 =\phi_m(K)\bigl(\mathop{\Res}\nolimits_{s,\pi}(\omega)\bigr).
\]
This proves the commutativity, the exactness, and the independence asserted above.

To prove the inclusion (\ref{eq:Witt-modulus}), 
we use the evaluation pairing defined by \cite[Lemma~5.6, (5.6.1)]{BRS22}. 
For connected $Y\in\Sm$ and an effective Cartier
divisor $D$ on $Y$, put $Y^\circ=Y\setminus|D|$. The pairing
is
\begin{equation}\label{eq:Witt-evaluation}
 \ev_D\colon 
 (\gamma G)(Y,0)\otimes_{\Z}
 \G_m(Y^\circ)\longrightarrow(\gamma G\otimes_{\MPST}\underline{\omega}^*\G_m)(Y,D)
 \xrightarrow{~\text{adj.}~} G(Y,D).
\end{equation}
Let $\varphi\in(\gamma G)(Y,0)=\Hom_{\MPST}(\underline{\omega}^*\G_m,G((Y,0)\otimes-))$ and $u\in\underline{\omega}^*\G_m(Y,D)=\G_m(Y^{\circ})$. 
Recall from {\it loc. ~ cit.} that the image of $\varphi\otimes u$ in the tensor product $(\gamma G\otimes_{\MPST} \underline{\omega}^*\G_m)(Y,D)$
is the element $\varphi\otimes u\otimes \Delta$, 
where 
$\Delta\in \MCor((Y,D),(Y,0)\otimes (Y,D))$  
is the graph of the diagonal  $\delta: Y^\circ\to Y\times Y^\circ$, $y\mapsto (y,y)$.
The adjuntion map 
\[\underline{\Hom}_{\MPST}(\underline{\omega}^*\G_m, G)\otimes_{\MPST} \underline{\omega}^*\G_m\to G\]
on this element is given by 
\[\varphi\otimes u \otimes \Delta\mapsto \Delta^*(\varphi((Y,D))(u))\in G(Y,D),\]
hence altogether 
\begin{equation}\label{eq: ev explicit}
\ev_D(\varphi\otimes u)= \Delta^*(\varphi(Y,D)(u)).
\end{equation}

We claim that the formula defining the isomorphism $\phi_m$ (see \eqref{eq:phi^1_m}) in \cite[\S11.7]{BRS22}
identifies its value, for $\xi\in W_m\Omega^{n-1}(Y)$ and $u\in\G_m(Y^\circ)$, by the following equality in $F(Y^\circ)$:
\begin{equation}\label{eq:phi-explicit}
 \ev_D(\phi_m(Y)(\xi)\otimes u)
   =\xi|_{Y^\circ}\cdot\dlog[u].
\end{equation}
Indeed, let
$p_1\colon Y\times Y^\circ\to Y$ and
$p_2\colon Y\times Y^\circ\to Y^\circ$ be the projections.
Now in {\it loc.~cit.} we set $r\coloneqq 1$, $q\coloneqq n$, the Witt-length
$m$, $\sY\coloneqq (Y,D)$, and $X\coloneqq Y$.
The cited formula is 
\[
\phi^1_{Y,(Y,D)}(\xi)(u)
=
p_1^*\xi\cdot\dlog[p_2^*u]\]
where the left hand side is a section of $G$ on 
$(Y,0)\otimes(Y,D)=(Y\times Y,\pr_2^*D)$. By \cite[Theorem 11.8]{BRS22}  the family \[\phi^1_{Y,(Y',D')}(\xi)(-)\colon u'\mapsto
\phi^1_{Y,(Y',D')}(\xi)(u'),\quad (Y',D')\in\MCor,\,u'\in\G_m(Y'\setminus |D'|)\]
equals the section
$\phi_m(Y)(\xi)\in(\gamma G)(Y,0)$ in the sense of \eqref{eq:
description of gamma by families}. By \eqref{eq: ev explicit} we get
\[
\ev_D(\phi_m(Y)(\xi)\otimes u)
=
\Delta^*\bigl(\phi^1_{Y,(Y,D)}(\xi)(u)\bigr)
\quad\text{in }G(Y,D).
\]
The corresponding element in
$F(Y^\circ)$ is therefore \eqref{eq:phi-explicit}.  
 
Let $\eta\in W_m\Omega_K^{n-1}$. 
By shrinking $Z$ and replacing $X$ by its inverse
image, we may assume that $\eta$ extends to
$\eta_Z\in W_m\Omega^{n-1}(Z)$. 
Taking $Y=X$, $D=Z$, $\xi=p^*\eta_Z$, and $u=\pi$ therefore
proves $(p^*\eta_Z)|_{X\setminus Z}\cdot\dlog[\pi]=\ev_D(\phi_m(X)(p^*\eta_Z)\otimes\pi)\in G(X,Z)$, hence \eqref{eq:Witt-modulus} after passing to $A$.

It remains to prove \eqref{eq:partialF}. 
Let $\eta\in W_m\Omega_K^{n-1}$. By shrinking $Z$ and replacing $X$ by its inverse
image, we may assume that $\eta$ (respectively $\pi$) extends to
$\eta_Z\in W_m\Omega^{n-1}(Z)$ (respectively to $\pi\in\calO(X)$). We need to show that $\partial_{F}((p^*\eta_Z)|_{X\setminus Z}\cdot\dlog[\pi])=\phi_m(Z)(\eta_Z)$, which proves \eqref{eq:partialF} after passing to $A$.  
Put $a:=\phi_m(X)(p^*\eta_Z)\in\gamma F(X)=\gamma G(X,0)$. 
By the description of $(p^*\eta_Z)|_{X\setminus Z}\cdot\dlog[\pi]$ in terms of the evaluation map, it suffices to show that after shrinking $Z$ and replacing $X$, we have
\begin{equation*}
\partial_F(\ev_Z(a\otimes\pi))=\phi_m(Z)(\eta_Z), 
\end{equation*}
where 
\begin{equation}\label{eq:proof of 5.3}
\partial_F\colon G_{(X,Z)}\to i_*\gamma G_{(Z,0)}
\end{equation}
is induced by the codimension-one case of Theorem \ref{thm:Gysin}.   
We give the comparison on the model $X$. 
Put
\[
 \overline{\square}^{(1)}:=(\P_k^1,\{0\}+\{\infty\}),\qquad
 \overline{\square}^{(1)}\times X:=\overline{\square}^{(1)}\times (X,0)=
 (\P_k^1\times X,(\{0\}+\{\infty\})\times X).
\]
 By
\cite[Corollary~4.5 and Remark~4.7]{BRS22}, the element
$a\in(\gamma G)(X,0)$ is represented by an element 
$b\in G(\overline{\square}^{(1)}\times X)$; the graph $\Gamma_{\pi}$ of $\pi\in\calO(X)\subseteq\G_m(X\setminus Z)=\underline{\omega}^*\G_m(X,Z)$ defines an element of $\Z_{\rm tr}(\overline{\square}^{(1)})(X,Z)=\MCor((X,Z),\overline{\square}^{(1)})\subseteq\Cor(X\setminus Z,\G_m)$, since the pullback of the modulus $\{0\}+\{\infty\}$ along the  map $\pi\colon X\to \P^1_k$ is $Z$. 
Consider the maps
\[
 g_\pi\colon X\longrightarrow\P^1_k\times X
\quad \text{and} \quad
 g_1\colon X\longrightarrow\P^1_k\times X,
\]
which are induced by the graph of $\pi$ and $1\in \sO(X)=\Hom(X,\A^1_k)$, respectively.
The graph of $g_\pi$ gives an admissible morphism of modulus pairs
$(X,Z)\to\overline{\square}^{(1)}\times X$, since the pullback of the modulus $(\{0\}+\{\infty\})\times X$ along $g_{\pi}$ 
is $Z$; the graph of $g_1$ gives one from $(X,0)$. Consequently,
\[
 g_\pi^*b\in G(X,Z),\qquad g_1^*b\in G(X,0)=F(X).
\]
Here we identify $g_\pi^*b, g_1^*b$ as elements in $F(X\setminus Z)$ via \eqref{eq:omegaCI-explicit}.
The evaluation formula in \cite[Lemma~5.6]{BRS22}, applied to the section $b\otimes\Gamma_{\pi}\in G(\overline{\square}^{(1)}\times X)\otimes\Z_{\rm tr}(\overline{\square}^{(1)})(X,Z)$, gives
\[
 \mathop{\ev}\nolimits_Z(a\otimes\pi)=g_\pi^*b-g_1^*b.
\]
Let $r_\pi$ denote the map $\gamma G_{(X,0)}\to G_{(X,Z)}/G_{(X,0)}$ defined by
\cite[(5.10.2)]{BRS22}, then $r_\pi(a)$ is locally in the quotient
$G(X,Z)/G(X,0)$. The graph formula
\cite[Lemma~5.10, (5.10.3)]{BRS22} says that
$r_\pi(a)$ is the class of $g_\pi^*b$. Since $g_1^*b$ is
in $G{(X,0)}$, we obtain
\begin{equation}\label{eq:evaluation-quotient}
 r_\pi(a)=[\mathop{\ev}\nolimits_Z(a\otimes\pi)].
\end{equation}

Let $\overline\partial_F\colon G_{(X,Z)}/G_{(X,0)}\to i_*\gamma G_{(Z,0)}$ be the isomorphism induced by the boundary $\partial_F$, see \eqref{eq:proof of 5.3}. 
The left
triangle of \cite[(7.16.2)]{BRS22} gives 
\[
\begin{tikzpicture}[>=stealth]
 \node (source) {$\gamma G_{(X,0)}$};
 \node[right=3cm of source] (quotient)
   {$G_{(X,Z)}/G_{(X,0)}$};
 \node[below=1.4cm of source] (divisor) {$i_*\gamma G_{(Z,0)}$};
 \draw[->] (source) -- node[above] {$r_{\pi}$} (quotient);
 \draw[->] (source) -- node[left] {$i^*$} (divisor);
 \draw[->,dashed] (divisor) -- node[below right] {$\beta$} (quotient);
\end{tikzpicture}
\]
where $\beta$ is the dotted isomorphism $(*)$ in
\cite[Claim~7.16.1]{BRS22}. Thus $r_{\pi}=\beta\circ i^*$.
In \cite[p.~62, definition of $\partial$]{BRS22}, the boundary is
defined as the quotient map followed by the inverse of this dotted
isomorphism. Hence $\overline\partial_F=\beta^{-1}$, or
equivalently $\beta=\overline\partial_F^{-1}$. Explicitly, these formulas give
\begin{equation}\label{eq:boundary-quotient}
 \overline\partial_F^{-1}(i^*a)
   =[\mathop{\ev}\nolimits_Z(a\otimes\pi)]
 \quad\text{locally in }G(X,Z)/G(X,0).
\end{equation}
Hence, by the naturality of $\phi_m$ together with $p\circ i={\rm id}_Z$, after shrinking $Z$ and replacing $X$ by its inverse image, we obtain
\[
\partial_F(\ev_Z(a\otimes \pi))=i^*a=i^*\phi_m(X)(p^*\eta_Z)=\phi_m(Z)(i^*p^*\eta_Z)=\phi_m(Z)(\eta_Z).
\]
This completes the proof of \eqref{eq:partialF}. 
\end{proof}

\begin{rmk}In particular, after identifying $\gamma F(K)$ with
$W_m\Omega_K^{n-1}$ by $\phi_m(K)^{-1}$, the map
\[
 \sigma_{s,\pi}\colon W_m\Omega_K^{n-1}\longrightarrow G(A,\fm_A^{-1}),
 \qquad \eta\longmapsto s(\eta)\cdot\dlog[\pi]
\]
splits \eqref{eq:Witt-Gysin-sequence}. Its class modulo
$W_m\Omega_A^n$ is independent of $s$ and $\pi$, since
\eqref{eq:partialF} identifies this class with the
inverse image of $\phi_m(K)(\eta)$ under the canonical
isomorphism $\overline\partial_F$.\end{rmk}

On the henselian local rings and fields considered here, the
canonical map $H_m^{n+1,n}\to\calH_m^{n+1,n}$ is an isomorphism,
since every Nisnevich covering admits a section. We use this
identification below.
For $L\in\Phi$, put $A=\calO_L$, $K=\kappa(L)$ and set
\[
\partial_L^R=(-1)^{n-1}\partial_L,
\]
where $\partial_L$ is the residue map in \eqref{eq:tame}. 
The tame residue sequence (\ref{eq:tame}) then reads
\begin{equation}\label{eq:tame-right}
 0\longrightarrow H^{n+1,n}_m(A)\longrightarrow H^{n+1,n}_{m,\tame}(L)
 \xrightarrow{~\partial_L^R~}H_m^{n,n-1}(K)\longrightarrow0.
\end{equation}
In the symbol notation \eqref{eq:symbol-notation} we have
\begin{equation}\label{eq:partial_L^R}
 \partial_L^R[\mathbf a,u_1,\ldots,u_{n-1},\pi\}
 =[\overline{\mathbf a},\overline u_1,\ldots,
   \overline u_{n-1}\},
\end{equation}
for ${\bf a}\in W_m(A)$, $u_i\in A^\times$, and a uniformizer $\pi$. 
Note that symbols with Witt coefficients in $W_m(A)$ are tame by (\ref{eq:description of tame sub}). 
By definition of the symbol and \eqref{eq: the quotient map}, we have 
\[[\mathbf a,u_1,\ldots,u_{n-1},\pi\}=q_m^n(L)(
 \mathbf a\,\dlog[u_1]\cdots\dlog[u_{n-1}]
 \cdot\dlog[\pi]).
\]

\begin{thm}\label{cor:tame=h^0 local}
We have a natural identification $H^{n+1,n}_{m,\tame}(L)=\widetilde{\calH}^{n+1,n}_m(\calO_L,\fm_L^{-1})$ for any $n\ge 0$, $m\ge 1$ and any $L\in\Phi$. 
\end{thm}

\begin{proof}
First assume $n\geq1$. Fix $L\in\Phi$ and set $A=\calO_L$ and $K=\kappa(L)$. 
The sequence \eqref{eq: Gysin sequence for stalks of H} 
yields the exact sequence 
\[
 0\longrightarrow H_m^{n+1,n}(A)\longrightarrow \widetilde{\calH}_m^{n+1,n}(A,\fm_A^{-1}) \xrightarrow{\partial_{\mathrm{BRS}}}
 H_m^{n,n-1}(K)\longrightarrow0. 
\]
Recall that $\partial_{\mathrm{BRS}}\coloneqq 
\overline\phi_m(K)^{-1}\circ\partial_{\calH_m^{n+1,n}}$. 
We compare this sequence with \eqref{eq:tame-right} using $q_m^n$. 
Take $a\in \widetilde{\calH}_m^{n+1,n}(A,\fm_A^{-1})$ and put $b=\partial_{\mathrm{BRS}}(a)$.
By the symbol presentation \eqref{eq:description of H^{n+1,n}}, one can choose a finite expression
\[
 b=\sum_{j=1}^N[\mathbf a_j,u_{j,1},\ldots,u_{j,n-1}\},
 \qquad \mathbf a_j\in W_m(K),\quad u_{j,i}\in K^\times.
\]
If we set
\[
 \eta\coloneqq \sum_{j=1}^N\mathbf a_j\,
 \dlog[u_{j,1}]\cdots\dlog[u_{j,n-1}]
 \in W_m\Omega_K^{n-1},
\]
then we have $q_m^{n-1}(K)(\eta)=b$. For $n=1$, the empty product
is $1$, so that $\eta=\sum_j\mathbf a_j\in W_m(K)$.

Choose $\pi$ and $s$ as in Proposition~\ref{prop:comparison}. 
By Proposition~\ref{prop:comparison},
\(
 a':=q_m^n(L)\bigl(\sigma_{s,\pi}(\eta)\bigr)\in \widetilde{\calH}_m^{n+1,n}(A,\fm_A^{-1}).
\)
Naturality of the Gysin boundary with respect to $q_m^n$,
the identification \eqref{eq:partialF} together with Lemma~\ref{lem:Witt-contraction} gives
\[
\begin{aligned}
 \partial_{\mathrm{BRS}}(a')
 &=\overline\phi_m(K)^{-1}  \partial_F\bigl(\sigma_{s,\pi}(\eta)\bigr)\\
 &=\overline\phi_m(K)^{-1}\gamma(q_m^n)(K)
       \phi_m(K)(\eta)\\
 &=q_m^{n-1}(K)(\eta)=b.
\end{aligned}
\]
Explicitly,
\[
 a'=\sum_{j=1}^N
 [W_m(s)(\mathbf a_j),s(u_{j,1}),\ldots,s(u_{j,n-1}),\pi\}.
\]
Its Witt coefficients lie in $W_m(A)$, and its first $n-1$
multiplicative entries are units in $A$. The symbol formulas
above, together with (\ref{eq:partial_L^R}), therefore show that $a'\in H^{n+1,n}_{m,\tame}(L)$ and that
$\partial_L^R(a')=b=\partial_{\mathrm{BRS}}(a')$.
Since $a-a'\in H_m^{n+1,n}(A)$ is unramified, this proves
$\widetilde{\calH}^{n+1,n}_m(A,\fm_A^{-1})\subseteq H^{n+1,n}_{m,\tame}(L)$, and that 
the right-hand square in the following diagram with exact rows commutes: 
\[
\xymatrix@C=1.7em{
0\ar[r]&H_m^{n+1,n}(A)\ar[r]\ar@{=}[d]&
\widetilde{\calH}^{n+1,n}_m(A,\fm_A^{-1})\ar[r]^-{\partial_{\mathrm{BRS}}}\ar@{^{(}->}[d]&
H_m^{n,n-1}(K)\ar[r]\ar@{=}[d]&0\\
0\ar[r]&H_m^{n+1,n}(A)\ar[r]&
H^{n+1,n}_{m,\tame}(L)\ar[r]^-{\partial_L^R}&
H_m^{n,n-1}(K)\ar[r]&0,
}
\]
which yields the equality of subgroups:
\begin{equation}\label{eq:reduced-modulus-tame}
 \widetilde{\calH}_m^{n+1,n}(A,\fm_A^{-1})
 =H_{m,\tame}^{n+1,n}(L)\subseteq H_m^{n+1,n}(L).
\end{equation}
If $n=0$, \cite[Theorem~11.8(1)]{BRS22} gives $\gamma W_m\calO=0$.
Exactness of $\gamma$ implies $\gamma\calH_m^{1,0}=0$, so the
Gysin sequence identifies $\widetilde{\calH}_m^{1,0}(A,\fm_A^{-1})$ with
$H_m^{1,0}(A)$. These are exactly the unramified
$\Z/p^m\Z$-characters, or equivalently the kernel of restriction
to $L^{\ur}$. Thus \eqref{eq:reduced-modulus-tame} also holds
for $n=0$.
\end{proof}

\printbibliography


\end{document}